\documentclass[11pt,letterpaper,reqno]{amsart}
\usepackage[T1]{fontenc}
\usepackage{lmodern,amssymb,microtype}
\usepackage[hmargin=1in,vmargin=0.96in,headheight=14pt]{geometry}
\usepackage[hidelinks,bookmarksnumbered=true]{hyperref}
\newtheorem{theorem}{Theorem}[section]
\newtheorem{corollary}[theorem]{Corollary}
\newtheorem{lemma}[theorem]{Lemma}
\newtheorem{proposition}[theorem]{Proposition}
\numberwithin{equation}{section}
\newcommand{\R}{\mathbb R}
\newcommand{\C}{\mathbb C}
\newcommand{\Z}{\mathbb Z}
\newcommand{\ind}{\operatorname{ind}}
\newcommand{\nul}{\operatorname{nul}_{b}}
\newcommand{\dd}{\mathop{}\!\mathrm d}
\newcommand{\Span}{\operatorname{span}_{\R}}
\newcommand{\Rea}{\operatorname{Re}}
\newcommand{\Ima}{\operatorname{Im}}
\newcommand{\ev}{\mathrm{ev}}
\newcommand{\entrylink}[2]{\href{#1}{\emph{#2}}}
\allowdisplaybreaks[1]
\title[The Morse index of the Costa deformations]{The Morse index of the deformations\\ of the Costa surface}
\author{Elham Matinpour}
\address{Department of Mathematics and Statistics, Auburn University,
  Auburn, AL 36849, USA}
\email{elm0135@auburn.edu}

\begin{document}
\begin{abstract}
We prove that every surface in the Hoffman--Meeks deformation of the Costa
surface has Morse index five and bounded nullity four. The bounded Jacobi
fields are the normal components of translations and rotation about the
vertical symmetry axis. We describe all the meromorphic differentials in
the Montiel--Ros representation and solve their real period equations
using the closing equations of the original immersion. This computes the
bounded nullity at every parameter, including the square torus. Continuity
then gives the index from Nayatani's calculation for the Costa surface.
We also determine the indices and bounded nullities in the four
reflection classes and for the half-surfaces and quarter-surfaces
bounded by the vertical symmetry planes, with Neumann or Dirichlet
boundary conditions.
\end{abstract}
\maketitle

\section{Introduction}

Costa constructed a complete minimal surface of genus one with two
catenoidal ends and one planar end \cite{Costa84}. Hoffman and Meeks, \cite{HM85},
proved that this surface is embedded. It belongs to a family
of embedded minimal surfaces in which the planar end becomes catenoidal.
Hoffman and Karcher describe this family and credit its construction to
joint work with Meeks \cite[Theorem~3.3 and \S4]{HK}. Following Chodosh and
Maximo \cite[\S7]{CM}, we write $\Sigma_t$ for the member whose conformal
compactification is the rectangular torus $\C/(\Z+it\Z)$, with
$1\le t<\infty$. The three ends correspond to $0$, $1/2$, and $it/2$.
At $t=1$ the torus is square, and $\Sigma_1$ is the original Costa surface.

The index of the Costa surface was determined through several earlier
estimates. In \cite{Nay90}, Nayatani proved a lower bound of three. Li, Tam,
Stenger, and Treibergs announced a computation \cite{LSTT}; Choe \cite{Choe} records
their bound $4\le\ind(\Sigma_1)\le5$ in his note added in proof. Nayatani, \cite{Nay} (also see \cite{Nay92}), subsequently obtained
$\ind(\Sigma_1)=5$. His calculation of the Gauss map on the
square torus also gives bounded nullity four.

Let $X\colon\Sigma\to\R^3$ be an oriented minimal immersion with unit
normal $N$ and second fundamental form $\mathrm{II}$. We use
$\Delta=\operatorname{div}\nabla$. The Morse index $\ind(\Sigma)$ is the
largest dimension of a real subspace of $C_c^\infty(\Sigma)$ on which
the second variation
\begin{equation}\label{eq:Q}
 Q(\phi)=\int_\Sigma
 \bigl(|\nabla\phi|^2-|\mathrm{II}|^2\phi^2\bigr)\dd\mu
\end{equation}
is negative definite \cite{FC}. Here $\dd\mu$ is the area measure of the
induced metric. We denote by $\mathcal J_b(\Sigma)$ the real vector space
of bounded solutions of
$\Delta\phi+|\mathrm{II}|^2\phi=0$ and write
$\nul(\Sigma)=\dim_\R\mathcal J_b(\Sigma)$.

\begin{theorem}\label{thm:main}
For every $1\le t<\infty$,
\[
 \ind(\Sigma_t)=5,\qquad \nul(\Sigma_t)=4.
\]
Choose coordinates in which the two vertical symmetry planes are
$\{x_1=0\}$ and $\{x_2=0\}$, and let $e_1,e_2,e_3$ be the standard
basis of $\R^3$. Then
\[
 \mathcal J_b(\Sigma_t)=\Span\bigl\{
 \langle e_1,N\rangle,\ \langle e_2,N\rangle,\ \langle e_3,N\rangle,\
 \langle e_3\times X,N\rangle\bigr\}.
\]
\end{theorem}

For the deformation family, Choe's vision-number argument, \cite{Choe}, gives an index
of at least three; its application to this family
is also noted by Chodosh and Maximo \cite{CM}.
Chodosh and Maximo improved the bound to four \cite[\S7]{CM}.
S. Chen, \cite{Chen}, gave another proof and exhibited a bounded Jacobi field in each of
the four reflection classes. In \cite{ChenOW},
Chen also described work in progress on the index for large deformation
parameters. In his 2025 lecture notes, \cite{ChodoshNotes}, Chodosh
lists the exact index along the family as an open question. General upper bounds for the sum
of index and nullity, in terms of genus and total curvature, are given
by Ejiri and Micallef \cite[Theorem~3.2]{EM}.

The four fields in Theorem~\ref{thm:main} are known to be bounded at
every parameter, see \cite{MR} and
\cite{Chen}. Our proof shows that there are no other
bounded Jacobi fields. Montiel and Ros identify such fields, modulo
translations, with meromorphic differentials satisfying residue and
real period conditions \cite[Theorems~3 and~4]{MR}. The torus is a
double cover of the sphere. By separating differentials according to
their sign under the interchange of the two sheets, we can describe
them using rational functions of the sphere coordinate. We obtain a
complex vector space of dimension three before imposing the real
period conditions.

We use the closing equations of the original immersion to solve
these period conditions. They express the scale of the Gauss map in
terms of two periods on the torus. After substitution, the remaining
real equations form a $2\times2$ system whose determinant is positive.
The differentials satisfying all the conditions form a real vector
space of dimension one.
We carry out the calculation both for $t>1$ and at the square torus,
where the orders of the Gauss map's poles are different. This gives
bounded nullity four throughout the family. Since this nullity is
constant and the Jacobi operators on the compact tori vary smoothly,
their index is constant and equal to the known value at the Costa surface.

The same argument determines the index in each of the four reflection
classes. Corollary~\ref{cor:reflection} gives index three for functions
that are even under both reflections and index zero for functions that
are odd under both. Each of the other two classes has index one, and
all four classes have bounded nullity one.
The Neumann and Dirichlet indices of the half-surfaces and
quarter-surfaces cut out by the vertical symmetry planes are given
in Corollary~\ref{cor:boundary}.

\begin{corollary}\label{cor:classification}
Every complete, connected, orientable, embedded minimal surface in $\R^3$
with finite total curvature, genus one, and three ends has index five
and bounded nullity four.
\end{corollary}
\begin{proof}
For an embedded surface with $r$ ends, the Jorge--Meeks formula gives
\[
 \int_\Sigma K\,\dd\mu
 =2\pi\bigl(\chi(\overline\Sigma)-2r\bigr),
\]
where $\overline\Sigma$ is the conformal compactification \cite{JM}.
In the present case $\chi(\overline\Sigma)=0$ and $r=3$, so the total
Gaussian curvature is $-12\pi$. Costa's classification
\cite{Costa89,Costa91} identifies the surface, up to a Euclidean motion
and a dilation, with a member of the deformation family. Both the index
and the dimension of the bounded Jacobi space are unchanged by these
operations. The conclusion follows from Theorem~\ref{thm:main}.
\end{proof}

For the standard Costa--Hoffman--Meeks surfaces with a planar middle
end, the index in genus $k$ is $2k+3$ and the bounded nullity is four.
Nayatani obtained these values for $1\le k\le37$ \cite{Nay92,Nay}, and
Morabito completed the calculation for all genera
\cite{Mor}. Morabito, \cite{MorDef}, also constructed local
deformations in which the directions of the ends can vary.

Sarenhu, \cite{Sar}, considered maps $cW$ on a range of rectangular tori, where $W$
is a meromorphic function of degree three with one triple pole and
$c>0$ varies freely. Extending Nayatani's calculation on the square
torus \cite[Theorem~5]{Nay}, Theorem~5.2 of Sarenhu's preprint
\cite{Sar} gives index six between two critical values of $c$ and
index five elsewhere. Here the index is the number of negative
eigenvalues of the operator associated to the map into $S^2$, as in
Section~\ref{sec:kernel}. Remark~4(ii) of that preprint states that
at each critical value there is a possibly branched minimal surface
with planar ends and index five, and that the other maps also occur
as extended Gauss maps of complete orientable minimal surfaces.
These statements do not establish embeddedness.

For the Costa deformation, the periods of the immersion determine the
scale of its Gauss map. The maps also have different ramification
orders. When $t>1$, every ramification point of the Costa Gauss map has
local degree two (Section~\ref{subsec:ramification}), whereas a triple
pole has local degree three. A rotation of the sphere preserves local
degree. Thus the Gauss maps with a triple pole in Sarenhu's family
cannot be obtained by rotating those of the deformed Costa surfaces.

Even indices do occur for complete minimal immersions in $\R^3$.
In \cite{MR}, Montiel and Ros computed index four for an immersion of genus zero
with four planar ends.
Chodosh and Maximo, \cite{CMfirst}, recall this example and ask whether a complete
embedded minimal surface can have positive even index. There are also examples whose ends are
all catenoidal. For each $r\ge4$, Kato and Tatemichi construct a
complete minimal immersion of a sphere punctured at $r$ points, with
flux vectors directed toward the vertices of a pyramid,
see \cite[Example~3.3]{KT}. The Gauss map has degree $r-1$,
and its index is $2r-4$, by Nayatani's calculation, \cite{Nay}, for these rational
maps. In particular, four catenoidal ends give an
example of index four, and five give an example of index six. The
individual ends are embedded. The whole immersion has self-intersections,
since the theorem of L\'opez and Ros excludes an embedded surface of
genus zero and finite total curvature other than the plane or the
catenoid \cite{LR}.

Toro Cardona, Granada-Palacio, and Miranda, \cite{TGM}, also use real periods and
continuity in their calculation of the index of the
L\'opez minimal Klein bottle.
\section{The torus and the periods of the immersion}\label{sec:data}

For $a\ge1$, let $E_a$ be the compact complex curve obtained by
adding the point at infinity to the affine cubic
\begin{equation}\label{eq:curve}
 W^2=P(z),\qquad P(z)=z(z+1)(z-a).
\end{equation}
Projection onto $z$ is a double cover of the sphere with four simple
branch values $-1,0,a,\infty$. The Riemann--Hurwitz formula, see
\cite{Forster}, gives
$2g(E_a)-2=2(-2)+4=0$, so $E_a$ has genus one.
Lemma~\ref{lem:elliptic} identifies $E_a$ with the rectangular torus
$\C/(\Z+it(a)\Z)$ by normalizing its periods.
Removing the points over $-1,a,\infty$ gives the domain of
$\Sigma_{t(a)}$. We take the point over infinity as the origin of the
rectangular torus. The point over $z=0$ belongs to the
minimal surface. The holomorphic differential
$\eta=\dd z/W$ determines the periods, and $|\eta|^2$ is the smooth
metric used in Section~\ref{sec:kernel}.

Let $g$ denote the stereographic Gauss map and $\dd h$ the height
differential, so $X_3=\Rea\int\dd h$ up to a constant.
Hoffman and Karcher's surfaces have genus $k-1$
\cite[Theorem~3.3]{HK}. Setting $k=2$ in their Weierstrass
representation \cite[(4.12)]{HK} gives
\[
 u^2=-\frac{(x+x^{-1})Z}{(Z-x)(Z+x^{-1})},\qquad
 g=\frac{\rho Z}{u(1+mZ)},\qquad
 \dd h_{\rm HK}=-\frac{(x+x^{-1})(1+mZ)\dd Z}{(Z-x)(Z+x^{-1})}.
\]
The first equation describes the torus in coordinates $Z,u$, where
$0<x\le1$. The constant $\rho>0$ is the scale of the stereographic
Gauss map. For $m>0$ its finite poles lie over
$Z=-1/m$, where the normal is vertical. The horizontal periods of
the immersion determine $m$ and $\rho$. They satisfy $m=0$ at
$x=1$ and $0<m<x$ for $0<x<1$
\cite[\S 4.9, (4.7), and Proposition~4.2]{HK}.

Put $Z=-xz$ and $a=x^{-2}$. The outer ends at $Z=x,-x^{-1}$
then lie over $z=-1,a$, respectively, and the middle end lies over
infinity. Substituting
$Z-x=-x(z+1)$ and $Z+x^{-1}=-x(z-a)$ into the equation for $u$
gives
\[
 u^2=\frac{(a+1)z^2}{W^2}.
\]
Choose the sign of $W$ so that $u=-\sqrt{a+1}\,z/W$.
The height differential becomes
\[
 \dd h_{\rm HK}
 =\frac{(a+1)(1-mxz)}{(z+1)(z-a)}\,\dd z
 =-(1+mx)\frac{\dd z}{z+1}+(1-m/x)\frac{\dd z}{z-a}.
\]
At either finite end $r\in\{-1,a\}$, a local coordinate $\xi$
satisfies $z-r=\xi^2$. Thus
$\dd z/(z-r)=2\,\dd\xi/\xi$, and the ratio of the absolute
residue at $a$ to that at $-1$ is
\[
 y=\frac{1-m/x}{1+mx}.
\]
A dilation by $1/(1+mx)$ preserves the Gauss map and replaces the
height differential by $\dd h=\dd h_{\rm HK}/(1+mx)$. Its residues
at the two outer ends are now $-2$ and $2y$. The Weierstrass
representation in these coordinates is
\begin{equation}\label{eq:data}
 \begin{aligned}
   b(z)&=(a-z)+y(z+1), & G&=\frac{W}{b(z)}, & g&=A G,\\
   \dd h&=-\frac{\dd z}{z+1}+y\frac{\dd z}{z-a}
       =\frac{b(z)\dd z}{(z+1)(z-a)} .
 \end{aligned}
\end{equation}
To obtain these formulas, use the definition of $y$ to write
$b(z)=(a+y)(1-mxz)$ and substitute for $Z$ and $u$ in $g$. This gives
\[
 A=\frac{\rho x(a+y)}{\sqrt{a+1}}>0.
\]
The closing equations for $y$ and $A$ are derived in
Subsection~\ref{subsec:immersionperiods}.

Near the middle end take $z=\xi^{-2}$. Integrating $\dd h$ and
choosing the additive constant in the height gives
\[
 X_3=-\log|z+1|+y\log|z-a|
     =2(1-y)\log|\xi|+O(|\xi|^2).
\]
Since $1-y=m(x+x^{-1})/(1+mx)$, the logarithmic term vanishes at
$a=t=1$, where $m=0$ and $y=1$. The middle end of the Costa surface
is therefore planar. For $0<m<x$, we have $0<y<1$, and the middle
end is catenoidal. Lemma~\ref{lem:range} proves the same range of $y$
directly from the closing equations.

\subsection{The rectangular periods}
On $-1<z<0$, the polynomial $P(z)$ is positive. Define $\gamma_R$
by going from $-1$ to $0$ with $W=\sqrt{P(z)}$ and returning from
$0$ to $-1$ with $W=-\sqrt{P(z)}$. At each endpoint the two
values of $W$ meet, so this defines a closed curve on $E_a$.
On $0<z<a$, one has $P(z)<0$. Define $\gamma_S$ by going from
$0$ to $a$ with $W=-i\sqrt{-P(z)}$ and returning with the
opposite sign.

These simple closed curves meet only at the point over $0$.
In the local coordinate $\sqrt z$, their tangent lines are the
imaginary and real axes. Their intersection is transverse,
so their algebraic intersection number is $1$ or $-1$.
In an oriented integral homology basis of a torus, this number is
the determinant of the two coordinate vectors. The coordinate matrix
therefore has an inverse with integer entries, which proves that
$\gamma_R,\gamma_S$ form an integral basis of $H_1(E_a;\Z)$.
With the orientations just chosen,
\[
 I_R=\oint_{\gamma_R}\eta>0,\qquad
 I_S=\oint_{\gamma_S}\eta\in i\R_{>0}.
\]
Define the period ratios of $z\eta$ by
\begin{equation}\label{eq:RS}
 R=\frac{1}{I_R}\oint_{\gamma_R}z\eta,\qquad
 S=\frac{1}{I_S}\oint_{\gamma_S}z\eta.
\end{equation}
When an integrand has a pole on one of these curves, its period is
taken on a small deformation of the curve that avoids the pole.
For the differentials in \eqref{eq:RS} and Lemma~\ref{lem:red},
the residues vanish. Two choices of deformation differ by small circles
around the poles. Each such circle has integral equal to $2\pi i$ times
the residue, so both choices give the same period.

\begin{lemma}\label{lem:elliptic}
The parameter $a$ gives the rectangular modulus
\begin{equation}\label{eq:modulus}
 t(a)=\frac{K(a/(a+1))}{K(1/(a+1))},\qquad
 K(s)=\int_0^{\pi/2}\frac{\dd\theta}{\sqrt{1-s\sin^2\theta}}.
\end{equation}
The map $a\mapsto t(a)$ is a strictly increasing bijection of
$[1,\infty)$ onto itself. Moreover, $-\tfrac12<R<0<S<\tfrac a2$.
\end{lemma}
\begin{proof}
On the return path of each cycle, both the sign of $W$ and the
direction of integration reverse. Hence
\[
 I_R=2\int_{-1}^0\frac{\dd z}{\sqrt{P(z)}},\qquad
 I_S=2i\int_0^a\frac{\dd z}{\sqrt{-P(z)}}.
\]
The singularities at the endpoints are inverse square roots and are
integrable. Substituting $z=-\cos^2\theta$ in the first integral
and $z=a\sin^2\theta$ in the second gives
\[
 I_R=4\int_0^{\pi/2}\frac{\dd\theta}{\sqrt{a+\cos^2\theta}},
 \qquad
 I_S=4i\int_0^{\pi/2}\frac{\dd\theta}{\sqrt{1+a\sin^2\theta}}.
\]
For $I_R$, write
$a+\cos^2\theta=(a+1)(1-\sin^2\theta/(a+1))$.
For $I_S$, first replace $\theta$ by $\pi/2-\theta$ and then
factor out $a+1$. This yields
\[
 I_R=\frac{4}{\sqrt{a+1}}K\!\left(\frac1{a+1}\right),\qquad
 I_S=\frac{4i}{\sqrt{a+1}}K\!\left(\frac a{a+1}\right).
\]

Integration of $\eta/I_R$ from the point over infinity defines a
holomorphic map
\[
 E_a\longrightarrow\C/(\Z+it(a)\Z),
 \qquad p\longmapsto\int_\infty^p\frac{\eta}{I_R}.
\]
Changing the path changes the integral by an integer combination of
$1$ and $it(a)$, because $\gamma_R,\gamma_S$ form a homology basis.
The map is therefore well-defined.
The differential $\eta$ has no zeros, as checked in
Section~\ref{sec:kernel}, so the map is a local biholomorphism.
Compactness makes it a finite covering. Its image on the fundamental
group contains both generators of the target lattice, so the covering
has degree one. It follows that the map is a conformal isomorphism.

The involution $W\mapsto-W$ fixes infinity and sends $\eta$ to
$-\eta$. It therefore acts by negation in the integral coordinate.
Its four fixed points correspond to the four half-periods.
The integral from infinity to $a$ is real along $[a,\infty)$,
because $P>0$ there. The point over $a$ is consequently the
nonzero real half-period $1/2$. Similarly, the integral along
$(-\infty,-1]$ is purely imaginary, so the point over $-1$ is
$it(a)/2$. The remaining point over $0$ is $(1+it(a))/2$.

The integrand defining $K(s)$ is strictly increasing in $s$ for
$0<\theta<\pi/2$. As $s\uparrow1$, it increases to
$1/\cos\theta$, whose integral diverges. In \eqref{eq:modulus},
the numerator is thus strictly increasing to infinity, while the
denominator is strictly decreasing to $K(0)=\pi/2$.
Both are continuous, and their values agree at $a=1$.
Their quotient is therefore a continuous, strictly increasing function
whose value is $1$ at $a=1$ and tends to infinity as $a\to\infty$.
It gives the required bijection.

The same substitutions in the periods of $z\eta$ give
\[
 -R=
 \frac{\displaystyle\int_0^{\pi/2}
       \frac{\cos^2\theta}{\sqrt{a+\cos^2\theta}}\dd\theta}
      {\displaystyle\int_0^{\pi/2}
       \frac{1}{\sqrt{a+\cos^2\theta}}\dd\theta},
 \qquad
 \frac Sa=
 \frac{\displaystyle\int_0^{\pi/2}
       \frac{\sin^2\theta}{\sqrt{1+a\sin^2\theta}}\dd\theta}
      {\displaystyle\int_0^{\pi/2}
       \frac{1}{\sqrt{1+a\sin^2\theta}}\dd\theta}.
\]
The quotients $-R$ and $S/a$ are positive. To compare them with $1/2$, pair
$\theta$ with $\pi/2-\theta$. For the first quotient, the paired
contribution to its numerator minus half its denominator is
\[
 \left(\cos^2\theta-\frac12\right)
 \left(\frac1{\sqrt{a+\cos^2\theta}}
       -\frac1{\sqrt{a+\sin^2\theta}}\right).
\]
For the second quotient, it is
\[
 \left(\sin^2\theta-\frac12\right)
 \left(\frac1{\sqrt{1+a\sin^2\theta}}
       -\frac1{\sqrt{1+a\cos^2\theta}}\right).
\]
Each product is negative except at $\theta=\pi/4$, because its two
factors have opposite signs. The two quotients are therefore strictly
less than $1/2$, proving $-\tfrac12<R<0<S<\tfrac a2$.
\end{proof}

\subsection{The periods of the immersion}\label{subsec:immersionperiods}
The Weierstrass representation recovers the immersion from its Gauss
map $g$ and height differential $\dd h$; see Osserman \cite{Oss}.
For two points $p_0,p_1$ on the punctured torus, the convention in
Hoffman and Karcher \cite[Theorem~2.1, (2.6)--(2.8)]{HK} gives
\[
 X(p_1)-X(p_0)=\Rea\int_{p_0}^{p_1}
 \left(\frac{g^{-1}-g}{2},\ \frac{i(g^{-1}+g)}{2},\ 1\right)\dd h.
\]
The immersion is single-valued precisely when the real parts of all
three component periods vanish. For the third component, $\dd h$
in \eqref{eq:data} is a real linear combination of $\dd z/(z+1)$
and $\dd z/(z-a)$. The integral of
either differential around a closed curve is $2\pi i$ times the
winding number of $z+1$ or $z-a$, and hence is purely imaginary.

For the horizontal components, \eqref{eq:data} gives
\[
 g\,\dd h=Az\eta,\qquad \dd h/g=A^{-1}z\eta/G^2.
\]
The periods of $z\eta$ are given by \eqref{eq:RS}.
The next lemma expresses the periods of $z\eta/G^2$ in terms of
those of $\eta$ and $z\eta$. It also treats $\eta/G^2$, whose
periods occur in Section~\ref{sec:periodmap}. Set
\begin{equation}\label{eq:coeff}
 \beta=\frac{y^2}{a}-1,\qquad
 \Gamma=2\left(1+\frac ya+\frac{y^2}{a^2}\right).
\end{equation}

\begin{lemma}\label{lem:red}
For every closed curve $\gamma$ in $E_a$ avoiding the poles of the
integrands,
\begin{equation}\label{eq:red}
 \oint_\gamma\frac{\eta}{G^2}=\oint_\gamma(\Gamma z-\beta)\eta,
 \qquad
 \oint_\gamma\frac{z\eta}{G^2}=\oint_\gamma(\beta z-2y)\eta.
\end{equation}
In each identity, the two integrands differ by the differential of a
single-valued meromorphic function on $E_a$.
\end{lemma}
\begin{proof}
Let $r$ be a root of $P$. Differentiating $W^2=P(z)$ gives
$2W\dd W=P'(z)\dd z$. Thus
\[
 \dd\!\left(\frac W{z-r}\right)
 =\frac{P'(z)(z-r)-2P(z)}{2(z-r)^2}\,\eta.
\]
Because $P$ is a monic cubic and $P(r)=0$, its expansion at $r$
reduces this identity to
\[
 \dd\!\left(\frac W{z-r}\right)
 =\frac12\left(z-r-\frac{P'(r)}{z-r}\right)\eta.
\]
Equivalently,
\[
 \frac{\eta}{z-r}
 =\frac{z-r}{P'(r)}\eta
  -\frac{2}{P'(r)}\dd\!\left(\frac W{z-r}\right).
\]
The last term has zero integral around every closed curve avoiding
its poles, since $W/(z-r)$ is a single-valued meromorphic function
on $E_a$.

For $f=1$ or $f=z$, expand $f/G^2=fb^2/P$ in partial fractions.
Its polynomial part is $0$ for $f=1$ and $(y-1)^2$ for $f=z$.
The coefficient of $(z-r)^{-1}$ is $f(r)b(r)^2/P'(r)$.
The preceding identity therefore replaces that term, after
multiplication by $\eta$, by
\[
 f(r)\left(\frac{b(r)}{P'(r)}\right)^2(z-r)\eta
\]
plus an exact meromorphic differential. The three ratios are
\[
 \frac{b(-1)}{P'(-1)}=1,\qquad
 \frac{b(0)}{P'(0)}=-\left(1+\frac ya\right),\qquad
 \frac{b(a)}{P'(a)}=\frac ya.
\]
For $f=1$, the coefficient of $z$ is
$1+(1+y/a)^2+(y/a)^2=\Gamma$, and the constant term is
$1-y^2/a=-\beta$.
For $f=z$, the polynomial part and the contributions from $r=-1,a$
give
\[
 (y-1)^2-(z+1)+\frac{y^2}{a}(z-a)=\beta z-2y.
\]
The contribution from $r=0$ is zero. We have obtained both identities
in \eqref{eq:red}, and in each case the difference of the integrands
is an exact meromorphic differential.
\end{proof}

For the first horizontal coordinate, the real parts of the periods
of $\dd h/g$ and $g\,\dd h$ must agree. For the second, their
imaginary parts must have opposite signs. These two requirements
are equivalent to
\begin{equation}\label{eq:horizontal}
 \oint_\gamma\dd h/g=\overline{\oint_\gamma g\dd h}
\end{equation}
for every closed curve $\gamma$ in the punctured torus.
It is enough to check $\gamma_R,\gamma_S$ and small loops around
the punctures, because these curves generate its first homology.

Both differentials in \eqref{eq:horizontal} have zero periods around
the small loops. For $g\,\dd h=Az\eta$, this follows at the two
finite punctures because $z\eta$ is regular there. At infinity,
$z=\xi^{-2}$ and $W=\xi^{-3}(1+O(\xi^2))$, so
\[
 z\eta=-2\bigl(\xi^{-2}+O(1)\bigr)\dd\xi
\]
has zero residue. Lemma~\ref{lem:red} expresses $z\eta/G^2$ as
$(\beta z-2y)\eta$ plus an exact meromorphic differential.
Both terms also have zero residues, so the small-loop periods of
$\dd h/g$ vanish as well.

On $\gamma_R$, the periods of $\dd h/g$ and $g\,\dd h$ are
$A^{-1}(\beta R-2y)I_R$ and $AR I_R$, respectively.
On $\gamma_S$, they are the same expressions with $R,I_R$
replaced by $S,I_S$. The numbers $R,S,A,\beta,y$ are real.
Complex conjugation therefore fixes the first pair of expressions
and changes the sign of the second pair, since $I_R$ is real and
$I_S$ is purely imaginary. Dividing \eqref{eq:horizontal} by
$I_R$ or $I_S$ and multiplying by $A$ gives
\begin{equation}\label{eq:close}
 \beta R-2y=A^2R,\qquad \beta S-2y=-A^2S.
\end{equation}
Define $p=-1/R$ and $q=1/S$. Solving the two equations separately
for $A^2$ gives
\[
 A^2=\beta+2yp=-\beta+2yq.
\]
Thus $\beta=y(q-p)$ and $A^2=y(p+q)$. Together with the value of
$\beta$ and Lemma~\ref{lem:elliptic}, this yields
\begin{equation}\label{eq:pq}
 p>2,\qquad q>\frac2a,\qquad
 p-q=\frac1y-\frac ya,\qquad A^2=y(p+q).
\end{equation}
These equations determine a unique pair $y,A>0$ for each $a$.
Indeed, the equation for $y$ is equivalent to
\[
 y^2+a(p-q)y-a=0.
\]
Its discriminant is $a^2(p-q)^2+4a>0$, and the product of its
two roots is $-a<0$. It has exactly one positive root.
Once this root is chosen, $A=\sqrt{y(p+q)}$ is uniquely determined.

\begin{lemma}\label{lem:range}
The closing equations give $y=1$ on the square torus and $0<y<1$
for every $a>1$.
\end{lemma}
\begin{proof}
The solution just obtained has $y>0$. The function
$y\mapsto1/y-y/a$ is strictly decreasing on $(0,\infty)$ and
takes the value $1-1/a$ at $y=1$. By \eqref{eq:pq}, it therefore
suffices to prove $p-q>1-1/a$ when $a>1$.

Replace $\theta$ by $\pi/2-\theta$ in the weighted mean for
$-R$ in Lemma~\ref{lem:elliptic}. Put $s=\sin^2\theta$ and
$w_c=(1+cs)^{-1/2}$. Then $-R$ is the mean of $s$ with weight
$w_{1/a}$, and $S/a$ is its mean with weight $w_a$.
For $a>1$, the ratio $w_a/w_{1/a}$ decreases with $s$ and satisfies
\[
 \frac1{\sqrt a}\le\frac{w_a}{w_{1/a}}
 =\sqrt{\frac{1+s/a}{1+as}}\le1.
\]
In the following integrals, $\theta$ ranges from $0$ to $\pi/2$.
The upper bound for the weight ratio in the numerator, and the
lower bound in the denominator, give
\[
 \begin{aligned}
 aq-1
 &=\frac{\int(1-s)w_a\,\dd\theta}{\int s w_a\,\dd\theta}\\
 &\le\sqrt a\,
 \frac{\int(1-s)w_{1/a}\,\dd\theta}
      {\int s w_{1/a}\,\dd\theta}
 =\sqrt a\,(p-1).
 \end{aligned}
\]
Since $a>1$ and $p>2$, we also have
$\sqrt a\,(p-1)<a(p-1)$. Hence $aq-1<a(p-1)$, or equivalently
$p-q>1-1/a$, which proves $y<1$.

At $a=1$, the two weights agree, so $p=q$. The positive root of
\eqref{eq:pq} is then $y=1$. Finally, solving the definition of
$y$ for the Hoffman--Karcher parameter gives
\[
 m=\frac{x(1-y)}{1+x^2y},\qquad x=a^{-1/2}.
\]
Thus the same inequalities give $m=0$ at $a=1$ and $0<m<x$ for
$a>1$, in agreement with the parameter range of the deformation.
\end{proof}
\section{Meromorphic differentials and bounded Jacobi fields}\label{sec:kernel}

\subsection{The Jacobi operator on the compact torus}
The holomorphic differential $\eta=\dd z/W$ has no zeros on $E_a$.
At a finite branch point of the projection onto $z$, the function $W$
is a local coordinate and
\[
             \eta=\frac{2\dd W}{P'(z)}.
\]
The denominator is nonzero at the branch point because the roots of
$P$ are simple. At infinity, take $z=\xi^{-2}$ and choose the sign
of $\xi$ so that
\[
 W=\xi^{-3}\bigl(1+O(\xi^2)\bigr),\qquad
 \eta=-2\bigl(1+O(\xi^2)\bigr)\dd\xi.
\]
Thus
\[
                         h_a=|\eta|^2
\]
is a smooth metric on the compact torus. In a local complex
coordinate $w$, it is $|\dd w|^2$ multiplied by the positive smooth
function $|\eta/\dd w|^2$.

The Gauss map extends across the ends to a smooth map
$N\colon E_a\to S^2$. Consider the elliptic operator
\begin{equation}\label{eq:operator}
                  L_a=-\Delta_{h_a}-|\dd N|_{h_a}^2 .
\end{equation}
Its number of negative eigenvalues, counted with multiplicity, is
$\ind(\Sigma_{t(a)})$, and restriction to the punctured torus
identifies its kernel with $\mathcal J_b(\Sigma_{t(a)})$.
The index identification is due to Fischer-Colbrie
\cite{FC}; the identification of the bounded
kernel also appears in Montiel and Ros \cite{MR}.
We recall the arguments because both identifications will be used
when the parameter varies.

In the induced metric of the immersion,
$|\dd N|^2=|\mathrm{II}|^2=-2K$. In dimension two, the expressions
$|\nabla\phi|^2\dd\mu$ and $|\dd N|^2\dd\mu$ are invariant under
conformal changes of metric. Consequently the quadratic form of
$L_a$ agrees with \eqref{eq:Q} for every smooth function supported
away from the three punctures. Its potential satisfies
\[
 \int_{E_a}|\dd N|_{h_a}^2\,\dd\mu_{h_a}
       =-2\int_{\Sigma_{t(a)}}K\,\dd\mu=24\pi.
\]

To compare the two indices, a compactly supported smooth function
on the punctured torus extends by zero to a smooth function on
$E_a$. This gives one inequality. For the reverse inequality, a
point in a surface has zero $W^{1,2}$-capacity. More explicitly,
in a coordinate disk the cutoff that is zero for
$|w|\le\varepsilon^2$, equals
$\log(|w|/\varepsilon^2)/|\log\varepsilon|$ for
$\varepsilon^2<|w|<\varepsilon$, and is one for
$|w|\ge\varepsilon$ has Dirichlet energy
$2\pi/|\log\varepsilon|$. Use these cutoffs at the three punctures.
Multiplying a smooth function on $E_a$ by their product approximates
that function in $W^{1,2}$ as $\varepsilon\downarrow0$.
Apply this approximation to a basis of the negative eigenspace of
$L_a$. The matrix of the quadratic form on the approximating
functions converges to the negative definite matrix on that basis.
It therefore remains negative definite for small $\varepsilon$.
Smoothing the cutoffs preserves this property and gives an equally
large negative subspace of $C_c^\infty(\Sigma_{t(a)})$. The two
indices are equal.

For the kernel, let $\phi$ be a bounded Jacobi field on the punctured
torus. In a coordinate disk around an end, its equation is
\[
           \Delta_{\R^2}\phi
              =-|\dd N|_{|\dd w|^2}^2\phi.
\]
The right-hand side is bounded. Extend it across the center of the
disk and solve the resulting Poisson equation on a smaller disk.
The solution can be taken in $W^{2,p}$ for every finite $p$, and is
in particular bounded. Subtracting it from $\phi$ leaves a bounded
harmonic function on the punctured disk. This function extends
harmonically across the puncture. It follows that $\phi$ extends
as a weak solution of $L_a\phi=0$, and elliptic regularity makes
the extension smooth. Conversely, every element of $\ker L_a$ is
bounded on the compact torus and restricts to a bounded Jacobi field.

\subsection{Ramification of the Gauss map}\label{subsec:ramification}
We first assume $a>1$, so that $0<y<1$. The zero of $b$ is
\[
                         z_* =\frac{a+y}{1-y}>a.
\]
Differentiation on the cubic gives
\begin{equation}\label{eq:B}
          \frac{\dd G}{\eta}=\frac{B}{2b^2},
          \qquad B=bP'-2b'P .
\end{equation}
At $r=-1,0,a$, the sign of $B(r)=b(r)P'(r)$ is respectively
$+,-,+$. Moreover,
\[
                 B(z_*)=-2b'P(z_*)>0,
\]
whereas the leading coefficient of the cubic $B$ is $b'=y-1<0$.
There is a root in each of
$(-1,0)$, $(0,a)$, and $(z_*,\infty)$. These three roots are
distinct. Since $B$ has degree three, they are all simple.

Above each root of $B$ lie two points with distinct nonzero values
of $W$. The function $z$ is a local coordinate at both points, and
\eqref{eq:B} shows that $\dd g$ has a simple zero there.
Thus these are six simple ramification points. The two points above
$z_*$ are simple poles of $g$. Infinity is also a simple pole,
since in the coordinate $z=\xi^{-2}$ the quotient $W/b$ has order
$-1$. At each of the three points above $-1,0,a$, the Gauss map
has a simple zero. Equation~\eqref{eq:B}, together with these local
orders, accounts for every ramification point and every pole of $g$.

Let $\mathcal V$ be the complex vector space of meromorphic
one-forms $\omega$ on $E_a$ with the following properties. At each
of the six ramification points, $\omega$ has a pole of order at most
two and has zero residue. At each of the three poles of $g$, it has
a zero of order at least two. It is regular everywhere else.
The real vector subspace $\mathcal H\subset\mathcal V$ consists
of the forms satisfying
\begin{equation}\label{eq:MR}
  \Rea\oint_\gamma (1-g^2,\ i(1+g^2),\ 2g)\,\omega=0,
       \qquad \gamma=\gamma_R,\gamma_S .
\end{equation}
Representatives of these cycles are taken to avoid the poles of
the integrands.
Write $F(\zeta)=(1-\zeta^2,i(1+\zeta^2),2\zeta)$, so that
the vector-valued differential in \eqref{eq:MR} is $F(g)\omega$.

\begin{lemma}\label{lem:representation}
For $a>1$, there is a real-linear isomorphism
\begin{equation}\label{eq:quotient}
 \ker L_a\big/\Span\{\langle e_i,N\rangle:1\le i\le3\}
                  \ \simeq\ \mathcal H .
\end{equation}
\end{lemma}
\begin{proof}
We apply the representation of Montiel and Ros
\cite[Theorems 3 and 4, and Proposition 2]{MR}. At a ramification point of order $m$
where $g$ is finite, their representation permits a pole of order
at most $m+1$ with zero residue. At an unramified simple pole of
$g$, it requires a zero of order at least two. The ramification
and pole orders computed above therefore give precisely the local
conditions defining $\mathcal V$.

For $\omega\in\mathcal H$, consider
\[
                         Y=\Rea\int F(g)\omega.
\]
At a pole of $g$, the prescribed double zero of $\omega$ makes
$F(g)\omega$ regular. At a ramification point, take a coordinate
$w$ centered there and put $g_0=g(0)$. Then
\[
 g=g_0+O(w^2),\qquad
 \omega=(c w^{-2}+O(1))\dd w,
\]
and hence
\[
 F(g)\omega=
       \bigl(cF(g_0)w^{-2}+O(1)\bigr)\dd w.
\]
In particular, each component has zero residue. Small loops around
the poles have zero periods, so the real conditions
\eqref{eq:MR} make $Y$ single-valued, up to its additive constant.
Away from its poles and possible branch points, it is a minimal
immersion with Gauss map $N$.

The support function $\langle Y,N\rangle$ is bounded at each
ramification point. Indeed,
\[
        Y=-\Rea\bigl(cF(g_0)/w\bigr)+O(1),\qquad
        N(w)=N(0)+O(|w|^2).
\]
Both the real and imaginary parts of $F(g_0)$ are perpendicular
to $N(0)$. Taking the normal component therefore removes the
possible unbounded term. The support function solves the Jacobi
equation by \cite[Theorem~3]{MR}, and the removability argument
above extends it smoothly across the ramification points.

Conversely, Proposition 2 and Theorem 3 of \cite{MR} construct such a map $Y$ from
each element of $\ker L_a$ outside the translation space. Its
differential satisfies exactly the local conditions and real periods
above by Theorem~4 of the same paper. Translating $Y$ by
$v\in\R^3$ changes its support function by $\langle v,N\rangle$
and leaves $\omega$ unchanged. The two constructions are inverse
after these translations are identified, which proves
\eqref{eq:quotient}.
\end{proof}

Ejiri and Kotani independently obtained the support function
representation \cite{EK}. Since $N$ is surjective, its three
coordinate functions are linearly independent. Consequently,
\[
                   \dim\ker L_a=3+\dim_\R\mathcal H.
\]

\subsection{Rational primitives}
Consider the involution $\sigma(z,W)=(z,-W)$. Its quotient is the
$z$-sphere. Both $G$ and $\eta$ change sign under $\sigma$, so
\[
                        U=\frac{\eta}{\dd G}=\frac{2b^2}{B}
\]
is a rational function of $z$. For an affine polynomial $f$, define
\begin{equation}\label{eq:basis}
      \omega_f=-G^{-1}\dd(fU),\qquad
      \omega_{\ev}=\dd(bU).
\end{equation}
The first differential is odd under $\sigma$ and the second is even.

\begin{proposition}\label{prop:basis}
For $a>1$, every $\omega\in\mathcal V$ has a unique expression
\[
          \omega=\omega_f+c_2\omega_{\ev},\qquad
          f(z)=c_0+c_1z,\qquad c_0,c_1,c_2\in\C.
\]
\end{proposition}
\begin{proof}
The conditions defining $\mathcal V$ are preserved by $\sigma$.
Thus the even and odd parts of a form in $\mathcal V$ again belong
to $\mathcal V$. If $\omega$ is even, its quotient by $\dd z$ is
an invariant meromorphic function and is therefore rational in $z$.
Hence $\omega$ is the pullback of a rational differential on the
$z$-sphere. If $\omega$ is odd, the same conclusion applies to
$-G\omega$.

We examine these rational differentials at each possible pole.
At a root $r$ of $B$, the function $z$ is a local coordinate at
either point above $r$, and
\[
                  G(z)=G(r)+O((z-r)^2),\qquad G(r)\ne0.
\]
Multiplication by $G$ therefore preserves the zero residue of a
differential with at most a double pole at $r$. On the sphere,
both rational differentials have at most double poles at the
three roots of $B$, all with zero residues.

There are no additional poles. At either point above $z_*$, the
double zero of $\omega$ cancels the simple pole of $G$ in the odd
case. At a finite branch point of the projection onto $z$, the
invariant form under consideration is regular on the torus.
A pole of the rational differential at the corresponding point
of the sphere would give a pole on the torus as well. Indeed, if
$z-r=\xi^2$, then
\[
              (z-r)^{-j}\dd z=2\xi^{1-2j}\dd\xi
                   \qquad (j\ge1).
\]
The rational differential is therefore regular at these branch values.
At infinity, $\omega=O(\xi^2)\dd\xi$ and
$G=O(\xi^{-1})$. An invariant differential in the coordinate
$\xi$, where $\sigma$ acts by $\xi\mapsto-\xi$, has an odd
coefficient. In the even case this improves the order of
$\omega$ to at least three; in the odd case $-G\omega$ has order
at least one. In both cases the rational differential is regular
in the coordinate $1/z=\xi^2$ at infinity.

A rational differential with these poles and zero residues is a
sum of terms $\alpha_r(z-r)^{-2}\dd z$. There is no polynomial
part because it is regular at infinity. Integrating these terms
gives a rational primitive of the form
\[
                         \frac{D}{B},\qquad \deg D\le3.
\]
Choose its additive constant so that it vanishes at $z_*$. Since
$B(z_*)\ne0$, its vanishing order there is the vanishing order of
$D$. Moreover, $P(z_*)>0$, so $z$ is a local coordinate at both
points above $z_*$. The vanishing order is therefore the same on
the torus and on the sphere.

For an even $\omega$, the primitive has derivative $\omega$,
which vanishes to order at least two at $z_*$. The primitive
therefore vanishes to order at least three. Hence $D$ is a constant
multiple of $b^3$, and $\omega$ is a multiple of $\dd(bU)$.
For an odd $\omega$, the primitive has derivative $-G\omega$.
The simple pole of $G$ leaves this derivative with a zero of order
at least one at $z_*$. The primitive has a double zero there, so
$D$ is divisible by $b^2$. Its remaining factor has degree at most
one. Absorbing a constant factor into this affine polynomial, the
primitive is $fU$, and $\omega=-G^{-1}\dd(fU)$.

It remains to verify that the forms in \eqref{eq:basis} satisfy
every defining condition of $\mathcal V$. At a root of $B$, the
functions $fU$ and $bU$ have at most simple poles, so their
derivatives have at most double poles with zero residues. Since
$G^{-1}(z)=G(r)^{-1}+O((z-r)^2)$ there, multiplication by
$G^{-1}$ preserves the zero residue of $\dd(fU)$.
At a finite zero of $G$, above a root of $P$, the function $fU$
is regular in $z-r=\xi^2$. Thus $\dd(fU)=O(\xi)\dd\xi$,
which cancels the simple pole of $G^{-1}$. The differential
$\dd(bU)$ is regular there as well.
At either point above $z_*$, the function $U$ has a double zero.
It follows that $\dd(fU)$ vanishes at least once, and
multiplication by $G^{-1}$ gives a zero of order at least two.
The function $bU$ has a triple zero, so its derivative has a
double zero.

At infinity, $fU$ is regular in $1/z=\xi^2$. Consequently
$\dd(fU)=O(\xi)\dd\xi$, and $G^{-1}=O(\xi)$ gives
$\omega_f=O(\xi^2)\dd\xi$. For the even form, direct expansion
of \eqref{eq:B} gives
\[
 B=b'z^3+3b(0)z^2+
          \bigl(2b(0)(1-a)+ab'\bigr)z-ab(0).
\]
The coefficients of $z^3$ and $z^2$ in
$b^3-(b')^2B$ both vanish. Since $b'\ne0$, this implies
\[
              bU=\frac{2b^3}{B}
                   =2(b')^2+O(z^{-2}).
\]
Therefore $\omega_{\ev}=O(\xi^3)\dd\xi$ at infinity, as
required.

Finally, the even and odd parts are independent. If an odd form
$\omega_f$ is zero, then its primitive $fU$ is constant. It
vanishes at $z_*$, so it is identically zero and $f=0$.
Similarly, $bU$ vanishes at $z_*$ but is not identically zero,
so it is nonconstant and $\omega_{\ev}\ne0$.
These observations prove uniqueness.
\end{proof}

\subsection{The square torus}
At $a=1$, the closing equations give $y=1$. The preceding
quantities become
\begin{equation}\label{eq:square}
 P=z^3-z,\qquad b=2,\qquad
 G=\frac{W}{2},\qquad B=2(3z^2-1),\qquad
 U=\frac{4}{3z^2-1}.
\end{equation}
There are four finite simple ramification points, the two points
above each of $z=\pm1/\sqrt3$. At infinity, $g$ has a triple
pole and ramification order two. Thus its local conditions at
infinity differ from those for $a>1$.

For $a=1$, let $\mathcal V$ be the complex vector space of
meromorphic one-forms
that have at most double poles with zero residues at the four
finite ramification points, vanish to order at least three at
infinity, and are regular elsewhere. Let $\mathcal H$ be the real
vector subspace of this $\mathcal V$ consisting of forms $\omega$
that satisfy
\[
  \Rea\oint_\gamma (1-g^2,\ i(1+g^2),\ 2g)\,\omega=0,
       \qquad \gamma=\gamma_R,\gamma_S.
\]
Here $g$ and the two cycles are taken on the square torus $E_1$.
The space $\mathcal V$ is defined by the local pole, residue, and
vanishing conditions. The subspace $\mathcal H$ contains those forms
for which all three components of the displayed vector-valued
differential have periods with zero real part around both cycles.
These are the real period equations \eqref{eq:MR}.

\begin{proposition}\label{prop:squarebasis}
At $a=1$, the isomorphism \eqref{eq:quotient} holds with the
spaces just defined. Moreover, every $\omega\in\mathcal V$ has
a unique expression
\[
          \omega=\omega_f+c_2\omega_{\ev},\qquad
          f(z)=c_0+c_1z,\qquad c_0,c_1,c_2\in\C,
\]
where the forms are given by \eqref{eq:basis} and
\eqref{eq:square}.
\end{proposition}
\begin{proof}
We first verify the local condition at infinity. With
$z=\xi^{-2}$, we have
\[
      g=\frac{A}{2}\xi^{-3}\sqrt{1-\xi^4}.
\]
Rotate the sphere and write $\widetilde g=-1/g$ near this
point. The rotated Gauss map has a zero of order three, so its
ramification order is two. The corresponding representing
differential is $\widetilde\omega=g^2\omega$, since
\[
 F(-1/g)g^2\omega
     =\bigl(-(1-g^2),\ i(1+g^2),\ -2g\bigr)\omega,
\]
which is $F(g)\omega$ rotated by angle $\pi$ about the second
coordinate axis. Montiel and Ros permit a pole of order at most
three with zero residue for $\widetilde\omega$ at this
ramification point \cite[Theorems~3 and~4]{MR}. Since $g^2$ has
a pole of order six, the order condition is precisely
$\operatorname{ord}_\infty\omega\ge3$.

The residue condition for $\widetilde\omega$ follows from the
other conditions defining $\mathcal V$. At every finite
ramification point, $g^2$ has no linear term in a centered local
coordinate, so $g^2\omega$ has zero residue there.
There are no other finite poles of $g^2\omega$. The global
residue theorem now gives
\[
                     \operatorname{Res}_\infty(g^2\omega)=0.
\]
Also, $\omega$ and $g\omega$ are regular at infinity. Thus every
component of $F(g)\omega$ has zero residue at every point of
$E_1$.

The three zeros of $g$ are simple and unramified. At these points,
the rotated map $\widetilde g$ has a simple pole and
$\widetilde\omega=g^2\omega$ has a zero of order at least two.
At the four finite ramification points, $g$ is finite and nonzero,
so multiplication by $g^2$ preserves the permitted pole order and
the zero residue.

The local conditions defining $\mathcal V$ are therefore those
of the Montiel--Ros representation, including at infinity.
In particular, for $\omega\in\mathcal H$ the real integral
$Y=\Rea\int F(g)\omega$ is single-valued up to translation.
Its support function is bounded at the finite ramification points
by the calculation in Lemma~\ref{lem:representation}. At infinity,
use the rotated expression. There $\widetilde g=O(\xi^3)$ and
$\widetilde\omega$ has a pole of order at most three and no
residue. The horizontal components of a primitive consequently
have poles of order at most two, while its vertical component is
regular because $\widetilde g\widetilde\omega$ is regular.
The horizontal components of the rotated normal are
$O(|\xi|^3)$. Hence the normal component of the primitive is
bounded. It extends smoothly by the removability argument for
$L_1$. Conversely, the Montiel--Ros representation of a kernel
element has these local orders and real periods. The ambiguity
is exactly translation, as in Lemma~\ref{lem:representation}.
This proves \eqref{eq:quotient} at $a=1$.

We next determine $\mathcal V$. Its even and odd parts under
$\sigma$ again belong to $\mathcal V$. As in
Proposition~\ref{prop:basis}, an even form is the pullback of a
rational differential on the $z$-sphere. For an odd form, the
same holds for $-G\omega$. At each of the two roots of $B$, this
rational differential has at most a double pole with zero residue,
because $\dd G=0$ there. It is regular at the finite branch values
$-1,0,1$. Indeed, a pole on the sphere would give a pole on the
torus, where the forms under consideration are regular.

The behavior at infinity can be described explicitly. An even
form has an odd coefficient in $\xi$, and its required vanishing
order is at least three. As a differential in $1/z=\xi^2$, it
therefore has a zero of order at least one. An odd form has an
even coefficient in $\xi$, so its vanishing order is at least
four. Multiplication by $G=O(\xi^{-3})$ leaves $-G\omega$
with order at least one. The corresponding rational differential
is therefore regular at infinity.

Each of these rational differentials has a rational primitive with
denominator $B$, which now has degree two. After subtracting its
value at infinity, write this primitive as
\[
                         \frac{D}{B},\qquad \deg D\le1.
\]
For an even form, the derivative of the primitive vanishes at
infinity in the coordinate $1/z$. Hence the primitive has no
$1/z$ term. Since $B=6z^2-2$, the coefficient of $z$ in $D$
must be zero. Its primitive is therefore a constant multiple of
$bU$, and the even form is a multiple of $\omega_{\ev}$.
For an odd form, no additional restriction is needed at infinity.
Since $U=8/B$, the primitive $D/B$ can be written as $fU$ with
$f$ affine. Thus the odd form is $\omega_f$.

Conversely, the forms in \eqref{eq:basis} have the required double
poles and zero residues at the finite roots of $B$. At a finite
zero of $G$, the derivative $\dd(fU)=O(\xi)\dd\xi$ cancels
the possible simple pole of $G^{-1}$, and $\dd(bU)$ is regular.
At infinity, $U=O(z^{-2})=O(\xi^4)$. For affine $f$, it follows
that
\[
       \dd(fU)=O(\xi)\dd\xi,\qquad
       \omega_f=O(\xi^4)\dd\xi,
       \qquad \omega_{\ev}=O(\xi^3)\dd\xi.
\]
Thus all three forms belong to $\mathcal V$. The primitives
$fU$ and $bU$ vanish at infinity. A zero derivative would make
one of them identically zero, which gives $f=0$ in the odd case
and is impossible for $bU$. Together with the distinct parities,
this proves uniqueness.
\end{proof}

\section{The real periods of the Jacobi differentials}\label{sec:periodmap}

Propositions~\ref{prop:basis} and~\ref{prop:squarebasis} express
every form in $\mathcal V$ using three complex coefficients.
The period equation in the third coordinate of \eqref{eq:MR}
eliminates the even part. The two horizontal coordinates give
two complex equations for the remaining coefficients. The
calculation below applies to all $a\ge1$, with the spaces
$\mathcal V$ and $\mathcal H$ at $a=1$ defined in the preceding
subsection.

\begin{proposition}\label{prop:rank}
For every $a\ge1$, the real vector space $\mathcal H$ is
\[
                          \mathcal H=i\R\,\omega_z,
\]
where $\omega_z$ is \eqref{eq:basis} with $f(z)=z$.
In particular, $\dim_\R\mathcal H=1$.
\end{proposition}
\begin{proof}
The identity $U\dd G=\eta$ gives
\begin{equation}\label{eq:products}
 \begin{aligned}
   G\omega_f&=-\dd(fU),\\
   G^2\omega_f&=f\eta-\dd(GfU),\\
   \omega_f&=-f\eta/G^2-\dd(fU/G).
 \end{aligned}
\end{equation}
For example,
$\dd(GfU)=G\dd(fU)+fU\dd G=-G^2\omega_f+f\eta$,
which proves the second identity. Differentiating $fU/G$ gives
the third. For the even form, differentiating $GbU$ gives the
first identity below. For the second, use
$2GbU\dd G=2Gb\eta=2\dd z$ in the derivative of $G^2bU$.
\begin{equation}\label{eq:even}
   G\omega_{\ev}=\dd(GbU)-b\eta,\qquad
   G^2\omega_{\ev}=\dd(G^2bU-2z).
\end{equation}
All the functions being differentiated are single-valued
meromorphic functions on $E_a$, so their differentials have zero
integral around every closed curve avoiding their poles.

Write
\[
             \omega=\omega_f+c_2\omega_{\ev},\qquad
             f(z)=c_0+c_1z.
\]
The third coordinate of \eqref{eq:MR} is
$\Rea\oint g\omega=0$. The odd part contributes zero because
$G\omega_f$ is exact. Since $b$ is affine,
$\oint_{\gamma_s}b\eta=b(s)I_s$ for $s=R,S$. Therefore
\[
              \oint_{\gamma_s}g\omega=-Ac_2 b(s)I_s.
\]
The numbers $R,S$ lie in $[-1,a]$, and $b$ is positive on this
interval, also when $a=y=1$. Thus $b(R),b(S)>0$. The period
$I_R$ is positive and real, so its real period equation gives
$\Rea c_2=0$. The period $I_S$ is positive imaginary, so the
other equation gives $\Ima c_2=0$. Hence $c_2=0$.

For the remaining form $\omega_f$, the two horizontal equations
in \eqref{eq:MR} say that the real parts of
$\oint\omega_f$ and $\oint g^2\omega_f$ agree, while their
imaginary parts have opposite signs. Equivalently,
\[
             \oint_{\gamma_s}\omega_f
                    =\overline{\oint_{\gamma_s}g^2\omega_f}.
\]
By \eqref{eq:products}, their periods can be computed using
$-f\eta/G^2$ and $A^2f\eta$, respectively. Applying
Lemma~\ref{lem:red} gives
\[
 \oint_{\gamma_s}\omega_f
    =\bigl((\beta-\Gamma s)c_0+(2y-\beta s)c_1\bigr)I_s,
 \qquad
 \oint_{\gamma_s}g^2\omega_f=A^2(c_0+s c_1)I_s.
\]
After division by $I_s$, conjugation contributes the factor
$\overline{I_s}/I_s$, which is $1$ for $s=R$ and $-1$ for $s=S$.
Consequently the two complex equations are
\begin{equation}\label{eq:complex}
 \begin{aligned}
 (\beta-\Gamma R)c_0+(2y-\beta R)c_1
      &= A^2(\overline{c_0}+R\overline{c_1}),\\
 (\beta-\Gamma S)c_0+(2y-\beta S)c_1
      &=-A^2(\overline{c_0}+S\overline{c_1}).
 \end{aligned}
\end{equation}

The closing equations of the original immersion give
\[
       2y-\beta R=-A^2R,\qquad
       2y-\beta S=A^2S.
\]
In the imaginary parts of \eqref{eq:complex}, the coefficients of
$\Ima c_1$ are therefore zero. The first imaginary equation is
\[
       (\beta+A^2-\Gamma R)\Ima c_0
             =(2y/S-\Gamma R)\Ima c_0=0.
\]
Its coefficient is strictly positive because $y,S,\Gamma>0$
and $R<0$. It follows that $\Ima c_0=0$. With this value, both
imaginary equations hold for every $\Ima c_1$.

For the real parts, the same closing equations give
$\beta-A^2=2y/R$ and $\beta+A^2=2y/S$. Divide the first real
equation by $R$ and the second by $S$. In terms of
$p=-1/R$ and $q=1/S$, the resulting system is
\begin{equation}\label{eq:real}
 \begin{pmatrix}
       2yp^2-\Gamma & -2A^2\\
       2yq^2-\Gamma &  2A^2
 \end{pmatrix}
 \begin{pmatrix}\Rea c_0\\ \Rea c_1\end{pmatrix}
       =\begin{pmatrix}0\\0\end{pmatrix}.
\end{equation}
The determinant of this matrix is
\[
                       4A^2\bigl[y(p^2+q^2)-\Gamma\bigr].
\]
The expression in brackets has a positive lower bound for every
parameter. Equations~\eqref{eq:pq} and
Lemma~\ref{lem:range} give
\[
 p>2,\qquad q>\frac2a,\qquad 0<y\le1,
 \qquad
 p-\frac1y=q-\frac ya>\frac{2-y}{a}\ge\frac1a.
\]
Using $p=1/y+q-y/a$ and then the last strict inequality above,
we obtain
\begin{align*}
 p^2+q^2
   &>2p+\frac{2q}{a}\\
   &=\frac2y+\frac{2y}{a^2}
          +2\left(1+\frac1a\right)\left(q-\frac ya\right)\\
   &>\frac2y+\frac{2y}{a^2}+\frac2a+\frac{2}{a^2}\\
   &=\frac{\Gamma}{y}+\frac{2}{a^2}.
\end{align*}
Multiplying by $y>0$ gives
\begin{equation}\label{eq:period-determinant-bound}
                y(p^2+q^2)-\Gamma>\frac{2y}{a^2}>0.
\end{equation}
The determinant is positive, so \eqref{eq:real} gives
$\Rea c_0=\Rea c_1=0$.

Every solution of the period equations therefore has
$c_0=c_2=0$ and $c_1\in i\R$. Conversely, these
coefficients satisfy \eqref{eq:complex} and the vertical equations,
so they do give every element of $\mathcal H$. The basis
propositions show that $\omega_z\ne0$ for all $a\ge1$.
Therefore $\mathcal H=i\R\omega_z$ has real dimension one.
\end{proof}
\section{Constancy of the index}\label{sec:const}

\subsection{The total index}

Take the two vertical reflection planes to be
$\Pi_1=\{x_1=0\}$ and $\Pi_2=\{x_2=0\}$, with their intersection
as the axis of rotation. Write
\[
             N_j=\langle e_j,N\rangle\quad (1\le j\le3),
             \qquad \phi_{\mathrm{rot}}=\langle e_3\times X,N\rangle.
\]

\begin{proof}[Proof of Theorem~\ref{thm:main}]
The representation \eqref{eq:quotient} holds for $a>1$ by
Lemma~\ref{lem:representation} and for $a=1$ by
Proposition~\ref{prop:squarebasis}. Together with
Proposition~\ref{prop:rank}, it gives
\[
                         \dim\ker L_a=3+1=4
                         \qquad (a\ge1).
\]
The functions $N_j$ are bounded Jacobi fields. None is zero, since
the Gauss map is nonconstant and hence maps the compact torus onto
the sphere. The limiting normals at the ends are vertical, so
$\phi_{\mathrm{rot}}$ is bounded by Montiel and Ros
\cite[Proposition~1(a)]{MR}. If $\phi_{\mathrm{rot}}$ vanished identically, the
rotation field would be tangent to the surface and its flow would
preserve it. A connected complete minimal surface of revolution is a
plane or a catenoid, contrary to the genus of $\Sigma_t$; see also
Chen \cite[\S2.1 and Proposition~3.3]{Chen}.

The reflection signs of these fields, with the first sign referring
to $\Pi_1$ and the second to $\Pi_2$, are
\[
\begin{array}{c|cccc}
 \text{field}&N_3&N_2&N_1&\phi_{\mathrm{rot}}\\ \hline
 \text{reflection signs}&(+,+)&(+,-)&(-,+)&(-,-)
\end{array}
\]
Taking the even or odd part under each reflection isolates the
corresponding term in any linear relation among these four
nonzero fields. They are therefore independent. The dimension
calculation shows that they span $\mathcal J_b(\Sigma_t)$.

To prove constancy of the index, we first check that the eigenvalues
vary continuously, including at $a=1$.
The integral formulas in Lemma~\ref{lem:elliptic} give smooth
functions $R$ and $S$ near every finite parameter. Solving
\eqref{eq:pq} for the positive root gives
\begin{equation}\label{eq:smooth}
        y=\frac{2}{\sqrt{(p-q)^2+4/a}+p-q},\qquad
        A=\sqrt{y(p+q)} .
\end{equation}
In particular $y(1)=1$, and $y$ and $A$ are smooth up to and
including the square torus.

The branch values $-1,0,a,\infty$ remain distinct at every finite
parameter, so the compact cubics \eqref{eq:curve} form a smooth proper
family. To identify nearby tori, lift the parameter vector field
$\partial/\partial a$ locally to the total space and combine the
lifts by a partition of unity. The resulting vector field still
projects to $\partial/\partial a$. Its flow exists for a common
short time on the compact fiber and identifies that fiber with
the nearby ones. At $a=1$ we use the forward flow.
The local coordinates of Section~\ref{sec:kernel} show that
$\eta$ and $h_a=|\eta|^2$ vary smoothly under these
identifications.

The sphere-valued map $N$ also varies smoothly. At finite $z$ it is
represented by $g=AW/b$, and the numerator and denominator have no
common zero. Near infinity, put $z=\xi^{-2}$ and
$W=\xi^{-3}\sqrt{(1+\xi^2)(1-a\xi^2)}$. The other
stereographic coordinate is
\[
      \frac{1}{g}
        =\frac{\xi\big((y-1)+(a+y)\xi^2\big)}
               {A\sqrt{(1+\xi^2)(1-a\xi^2)}} .
\]
The denominator is nonzero near $\xi=0$, including when $a=1$.
Hence $N$ and the potential $|\dd N|_{h_a}^2$ vary smoothly through
$a=1$. For $a>1$ there are two finite poles
and a simple pole at infinity; at $a=1$ there is a single triple
pole at infinity.

Let $\lambda_1(a)\le\lambda_2(a)\le\cdots$ be the eigenvalues
of $L_a$, counted with multiplicity. Fix a finite parameter $a_0$
and identify the nearby tori as above. Choose a constant
$C>1+\sup|\dd N|_{h_a}^2$, where the supremum is over these tori
and nearby parameters. The quadratic form of $L_a+C$ is the sum
of the Dirichlet energy and the integral of
$(C-|\dd N|_{h_a}^2)\phi^2$. Smooth convergence of the metric,
volume form, and potential gives, for every $\phi\in W^{1,2}$,
upper and lower bounds by $1+\varepsilon$ and $1-\varepsilon$
times the corresponding form at $a_0$, where $\varepsilon\to0$
as $a\to a_0$. The squared $L^2$ norms satisfy the same bounds.
The min--max principle \cite[\S XIII.1]{RSpectral} therefore gives
\[
 \frac{1-\varepsilon}{1+\varepsilon}
       \bigl(\lambda_j(a_0)+C\bigr)
 \le \lambda_j(a)+C
 \le \frac{1+\varepsilon}{1-\varepsilon}
       \bigl(\lambda_j(a_0)+C\bigr).
\]
Letting $a\to a_0$ proves continuity of each eigenvalue.

Suppose $L_{a_0}$ has $k$ negative eigenvalues. Here $k\ge1$,
because the constant function has negative quadratic form.
Since the kernel has dimension four,
\[
 \lambda_k(a_0)<0
 =\lambda_{k+1}(a_0)=\cdots=\lambda_{k+4}(a_0)
 <\lambda_{k+5}(a_0).
\]
The two strict inequalities persist near $a_0$. All zero
eigenvalues at a nearby parameter must lie in the four intervening
positions. There are exactly four of them, so each of these
positions remains zero. The number of negative eigenvalues is
therefore locally constant on $[1,\infty)$. Nayatani's computation
gives $\ind(\Sigma_1)=5$, \cite{Nay}.
Connectedness of the parameter interval and
Lemma~\ref{lem:elliptic} now give $\ind(\Sigma_t)=5$ for every
$1\le t<\infty$.
\end{proof}

\subsection{The four reflection classes}
Write $\tau_j$ for reflection in $\Pi_j$. The signs $+$ and $-$
mean that $u\circ\tau_j=u$ and $u\circ\tau_j=-u$, respectively.
In the table below, the first sign refers to $\Pi_1$ and the second
to $\Pi_2$. The index and bounded nullity are computed on functions
with the indicated pair of signs.

\begin{corollary}\label{cor:reflection}
For every $1\le t<\infty$, the indices, bounded nullities, and
bounded kernels of the four reflection classes are given below.
\[
\begin{array}{c|cccc}
 \text{reflection signs}&(+,+)&(+,-)&(-,+)&(-,-)\\ \hline
 \text{index}&3&1&1&0\\
 \text{bounded nullity}&1&1&1&1\\
 \text{bounded kernel generator}&N_3&N_2&N_1&\phi_{\mathrm{rot}}
\end{array}
\]
\end{corollary}
\begin{proof}
On the compact cubic, the reflections are
\[
 \tau_1(z,W)=(\overline z,-\overline W),\qquad
 \tau_2(z,W)=(\overline z,\overline W).
\]
The coefficients in \eqref{eq:data} are real, so
\[
 g\circ\tau_1=-\overline g,\qquad
 g\circ\tau_2=\overline g,\qquad
 \tau_j^*\dd h=\overline{\dd h}\quad(j=1,2).
\]
Choose the horizontal additive constants so that the point over
$z=0$ lies on the $x_3$-axis. Applying these identities to the three
Weierstrass differentials and taking the real parts of their integrals gives
\[
 X\circ\tau_1=(-X_1,X_2,X_3),\qquad
 X\circ\tau_2=(X_1,-X_2,X_3).
\]
The metric $h_a$ and potential $|\dd N|_{h_a}^2$ are invariant
under both involutions, and $L_a$ preserves each of the four
parity spaces. The cutoff argument in Section~\ref{sec:kernel}
can be performed with cutoffs invariant under both reflections,
so the negative eigenvalue count in each compact parity space
equals the corresponding index on $\Sigma_t$.

The two involutions act smoothly on the entire family of cubics.
Average the lift of $\partial/\partial a$ used above over the
four-element group they generate. The averaged vector field still
projects to $\partial/\partial a$ and is invariant under the
group. Its flow commutes with the reflections, so the resulting
local identifications carry each parity space to the same parity
space on the base fiber. The preceding comparison of quadratic
forms and the min--max principle apply on each of these fixed
spaces. Their eigenvalues are therefore continuous in $a$.

Theorem~\ref{thm:main} gives exactly one bounded Jacobi field in
each class, as listed in the table. In a fixed class, the negative
and positive eigenvalues adjacent to this single zero remain
strictly negative and positive under a small change of parameter.
If the class has no negative eigenvalues, the second eigenvalue
remains positive and the nullity remains one, so its index also
remains zero. Hence each of the four indices is locally constant.
For the Costa surface, Chen records the values $3,1,1,0$, obtained
from Nayatani's calculation \cite{Chen}. They hold
throughout the connected family.
\end{proof}

\subsection{Half-surfaces and quarter-surfaces}
We use $\mathrm N$ for the Neumann condition and $\mathrm D$ for
the Dirichlet condition. The boundary
index is computed from \eqref{eq:Q} on compactly supported
$W^{1,2}$ functions whose trace vanishes on the Dirichlet sides;
there is no trace restriction on the Neumann sides. Boundary
nullity means the dimension of bounded Jacobi fields satisfying
$\partial_\nu u=0$ on the Neumann sides and $u=0$ on the
Dirichlet sides, where $\nu$ is the conormal.

\begin{corollary}\label{cor:boundary}
Let
\[
 H_{t,j}=\Sigma_t\cap\{x_j\ge0\}\quad (j=1,2),\qquad
 \Omega_t=\Sigma_t\cap\{x_1\ge0,\ x_2\ge0\}.
\]
For every $1\le t<\infty$, either half-surface satisfies
\[
 \ind_{\mathrm N}(H_{t,j})=4,\qquad
 \ind_{\mathrm D}(H_{t,j})=1,\qquad
 \operatorname{nul}_{b,\mathrm N}(H_{t,j})
 =\operatorname{nul}_{b,\mathrm D}(H_{t,j})=2.
\]
If $\{j,k\}=\{1,2\}$, its bounded Neumann kernel is spanned by
the restrictions of $N_3,N_k$, and its bounded Dirichlet kernel
is spanned by the restrictions of $N_j,\phi_{\mathrm{rot}}$.
For the quarter-surface, the first boundary condition in the table
refers to $\Pi_1$ and the second to $\Pi_2$.
\[
\begin{array}{c|cccc}
 \text{boundary conditions}&\mathrm{NN}&\mathrm{ND}&\mathrm{DN}&\mathrm{DD}
 \\ \hline
 \text{index on }\Omega_t&3&1&1&0\\
 \text{bounded nullity on }\Omega_t&1&1&1&1\\
 \text{bounded kernel generator}&N_3&N_2&N_1&\phi_{\mathrm{rot}}
\end{array}
\]
In particular, the free boundary Morse indices of the half- and
quarter-surfaces are four and three, respectively.
\end{corollary}
\begin{proof}
Even extension across a reflection plane identifies the Neumann
form domain on a half-surface with the even form domain on the
full surface. Odd extension identifies the Dirichlet form domain
with the odd one. These extensions multiply the quadratic form
and squared $L^2$ norm by two. Applying both reflections gives
the analogous identification for a quarter-surface and multiplies
both quantities by four. Each boundary index therefore equals the
index of the corresponding parity space. For a half-surface this
space is the orthogonal sum of the two classes with the specified
parity under $\tau_j$. Corollary~\ref{cor:reflection} gives the
stated sums and the quarter-surface indices.

Even and odd extension also identify the bounded kernels. Away from a
corner, the Neumann or Dirichlet condition makes the even or odd
extension, respectively, a weak solution across the boundary.
Elliptic regularity makes the extension smooth. Apart from the three
ends, the only point fixed by both reflections lies over $z=0$.
At this corner of the quarter-surface,
use the local coordinate $w=\int\eta$,
centered at the point over $z=0$. Since
$\tau_2^*\eta=\overline\eta$ and
$\tau_1^*\eta=-\overline\eta$, the involutions act there as
$w\mapsto\overline w$ and $w\mapsto-\overline w$.
The two sides therefore meet at a right angle. Even or odd
reflection across each side gives a single-valued bounded
solution on the punctured disk, since the reflections commute.
The removable-point argument of Section~\ref{sec:kernel} extends
it across the corner. After reflection, the same argument applies
at the three punctures representing the ends. Consequently every
bounded boundary field extends to a bounded field on the full
surface with the prescribed parities. Restriction gives the inverse
map, so the kernel descriptions follow from
Corollary~\ref{cor:reflection}.

Finally, the bounding planes have zero second fundamental form,
so the natural boundary condition for the free boundary second
variation is Neumann; see Chen \cite[\S\S2--3]{Chen}.
Its index is therefore the Neumann index above.
\end{proof}

\subsection{Positive eigenvalues in the normalized flat metric}
We can also bound the first positive eigenvalue when the
horizontal period is normalized to one. In the coordinate
$\zeta=\int\eta/I_R=u+iv$ of Lemma~\ref{lem:elliptic}, we have
$h_a=I_R^2|\dd\zeta|^2$. The normalized flat Jacobi operator is
\[
 I_R^2L_a=-\Delta_{|\dd\zeta|^2}
             -|\dd N|_{|\dd\zeta|^2}^2.
\]
Its eigenvalues are $I_R^2\lambda_j(a)$, and
Theorem~\ref{thm:main} identifies the first positive one as
$I_R^2\lambda_{10}(a)$. Write $t=t(a)$. On the span of $1$ and
the ten functions
$\cos(2\pi k v/t),\sin(2\pi k v/t)$, $1\le k\le5$, the
Rayleigh quotient of the flat Laplacian is at most $(10\pi/t)^2$,
the largest eigenvalue of these Fourier modes. Subtracting the
nonnegative potential only decreases this quotient. The trial
space has dimension eleven, so min--max bounds the eleventh
eigenvalue of $I_R^2L_a$ by the same quantity. In particular,
\[
        0<I_R^2\lambda_{10}(a)\le I_R^2\lambda_{11}(a)
          \le (10\pi/t)^2\longrightarrow0
        \qquad (t\to\infty).
\]

This estimate concerns the eigenvalues of \(I_R^2L_a\), computed
in the flat metric whose horizontal period is one. Since
\(I_R(a)\to0\), it does not imply that \(\lambda_{10}(a)\to0\).
Indeed, Lemma~\ref{lem:elliptic} and \(K(0)=\pi/2\) give
\[
 I_R(a)=\frac{4}{\sqrt{a+1}}K\!\left(\frac1{a+1}\right)
       \sim\frac{2\pi}{\sqrt a}\longrightarrow0.
\]
More generally, the same argument shows that
\(I_R(a)^2\lambda_k(a)\to0\) for every fixed \(k\ge10\).
For this, take the constant function and the sine and cosine modes
of orders \(1,\ldots,k\) in the variable \(v\). Their span has
dimension \(2k+1\), and the same min--max argument gives
\[
 0<I_R(a)^2\lambda_k(a)
   \le I_R(a)^2\lambda_{2k+1}(a)
   \le (2\pi k/t)^2\longrightarrow0
   \qquad (t\to\infty).
\]
The compact tori degenerate as \(t\to\infty\), and the spectral
continuity used above applies only at finite parameters.
 
\section*{Use of AI tools}
The author used ChatGPT to help check her calculations,
 proofread the manuscript, and revise the exposition.
ChatGPT also suggested and helped develop supplementary arguments
concerning the four reflection classes (Subsection~5.2),
half-surfaces and quarter-surfaces (Subsection~5.3), and positive
eigenvalues in the normalized flat metric (Subsection~5.4).

\end{document}